\documentclass[10pt]{amsart}
\usepackage{amssymb}
\usepackage[mathscr]{eucal} 
\usepackage{amsmath}
\usepackage{epsfig}
\usepackage{amscd}
\usepackage{mathrsfs}
\usepackage{tikz-cd}
\usepackage{mathtools} 

\newcommand{\chC}[1]{\boldsymbol{Ch}(\mathscr{#1})} 
\newcommand{\pCh}[1]{\boldsymbol{pCh}^{#1}} 
\newcommand{\pChC}[2]{\boldsymbol{pCh}^{#1}(\mathscr{#2})}  
\newcommand{\abs}[1]{\lvert#1\rvert} 
\newcommand{\map}[3]{#1\colon #2 \to #3} 
\newcommand{\Hom}[3]{\mbox{Hom}_{#1}(#2, #3)} 
\newcommand{\nCr}[2]{\left(\begin{matrix}#1\\#2\end{matrix}\right)} 

\makeatletter
\DeclareRobustCommand{\tvdots}{%
  \vbox{\baselineskip4\p@\lineskiplimit\z@\kern0\p@\hbox{.}\hbox{.}\hbox{.}}}
\makeatother

\newtheorem{theorem}{Theorem}[section]
\newtheorem{lemma}[theorem]{Lemma}
\newtheorem{proposition}[theorem]{Proposition}
\newtheorem{corollary}[theorem]{Corollary}
\newtheorem{definition}[theorem]{Definition}
\newtheorem{example}[theorem]{Example}

\theoremstyle{remark}
\newtheorem{remark}[theorem]{Remark}

\begin{document}

\title[Complexes and spectral sequences]
{Higher dimensional complexes and their spectral sequences}

\author[Frank Neumann]
{Frank Neumann}
\address{Dipartimento di Matematica 'Felice Casorati'\\
Universit\`a di Pavia\\
via Ferrata 5, 27100 Pavia, Italy}
\email{frank.neumann@unipv.it}

\author[Andrew Phimister]
{Andrew Phimister}
\address{School of Computing and Mathematical Sciences\\
University of Leicester\\
University Road, Leicester LE1 7RH, United Kingdom}
\email{andyph1@hotmail.com}

\date{} 

\begin{abstract}
We introduce a generalisation of cochain complexes to complexes of higher dimensions called $k$-polycomplexes and explore their basic structure as well as the associated spectral sequences arising from filtrations of their respective total complexes. 
\end{abstract}

\maketitle

\section{Introduction}

Cochain complexes are among the basic organising structures of homological algebra. Their usefulness rests on the interaction between a grading and a differential whose square vanishes, allowing one to define cohomology and to compare algebraic objects up to quasi-isomorphism. Many familiar constructions arise by enriching this structure with additional gradings or differentials. Two such directions should be distinguished. In one, the differential is replaced by an endomorphism satisfying \(d^N=0\) for some \(N\geq 2\); the resulting objects, known as \emph{\(N\)-complexes}, have been studied in a range of settings since the work of Mayer~\cite{Ma1,Ma2}; see, for example,~\cite{AbL,Du,Ku}. In another direction, one retains square-zero differentials but allows several compatible differentials to act along independent grading directions. Multicomplexes, which extend the familiar bicomplex formalism and are rooted in work of Wall~\cite{Wall}, belong to this second line of development; see also~\cite{KhQi, LiWhZi,MuRo} for further approaches and applications.

The present article concerns a further step in the second direction: complexes with an arbitrary finite number of grading directions. A bicomplex has two gradings and two anticommuting differentials, while a tricomplex has three; the same pattern suggests a natural notion of a \(k\)-dimensional complex for every \(k\geq 1\). We call such an object a \emph{\(k\)-polycomplex}. Although bicomplexes and, in some applications, tricomplexes are well established, the general \(k\)-dimensional framework has received comparatively little systematic treatment. The purpose of this paper is to develop its basic categorical and homological structure, and to explain how the classical spectral-sequence methods associated with bicomplexes extend to this higher-dimensional setting. The notion of a \(k\)-polycomplex was introduced in~\cite{Phim}; here we develop that framework and study its interaction with totalisation and filtrations.

A central feature of a polycomplex is that its several gradings can be combined in more than one way. The most familiar construction is the \emph{total complex}, obtained by summing all grading coordinates and combining the differentials. In higher dimensions, however, one can also totalise only a chosen collection of coordinates, retaining the others as gradings. This leads to the \emph{partialisation functors} introduced below. They provide a systematic way to pass from a \(k\)-polycomplex to a lower-dimensional polycomplex without changing its total complex. In particular, they allow questions about arbitrary-dimensional objects to be reduced to the setting of bicomplexes, where the standard constructions of spectral sequences are available.

The paper has three main aims. We establish foundational properties of \(k\)-polycomplexes. In particular, we describe their relationship with iterated categories of cochain complexes and show how the usual categorical structures extend to polycomplexes. This places the higher-dimensional definition in the same categorical framework as ordinary complexes and bicomplexes.

We define partialisation functors, which combine selected grading directions while preserving the total complex. We examine their basic functorial properties and describe how successive partialisations can, or cannot, amount to full totalisation. These constructions give a flexible language for organising the different ways in which a polycomplex can be viewed as a lower-dimensional object.

For a non-negatively graded \(k\)-polycomplex, we construct spectral sequences from natural filtrations of its total complex. The filtrations are indexed by nonempty proper subsets of the \(k\) grading directions, yielding \(2^k-2\) canonical choices. Each associated spectral sequence converges to the cohomology of the total complex. We identify the complexes appearing on the relevant pages in terms of slices of the original polycomplex, and relate the spectral sequences arising from nested subsets of grading directions.

The spectral-sequence results make explicit how the familiar horizontal and vertical spectral sequences of a bicomplex fit into a larger family. For a tricomplex, the construction gives six canonical filtrations: three are determined by a single grading coordinate and three by sums of pairs of coordinates. In general, choosing a nonempty proper subset of the coordinates determines a filtration by the sum of those coordinates. The corresponding associated graded pieces are built from slices on which that sum is fixed, and the differentials in the chosen directions no longer contribute to the differential on the associated graded object. This description explains the geometric organisation of the \(E_1\)-pages and provides a practical route to the spectral sequences in arbitrary dimension.

The paper is organised as follows. Section~2 introduces \(k\)-polycomplexes and establishes their basic categorical properties, including their description as cochain complexes of \((k-1)\)-polycomplexes. Section~3 defines the totalisation and partialisation functors and proves their principal properties. Section~4 studies the spectral sequences associated with the canonical filtrations of a non-negatively graded polycomplex, describes their pages in terms of lower-dimensional slices, and compares the spectral sequences arising from nested choices of grading directions.
\newline

\paragraph{\textit{Conventions.}}
Throughout, \(R\) denotes a unital commutative ring, and \(R\text{-}\mathbf{mod}\) the category of \(R\)-modules. We write \(\mathbf{Ch}\) for the category of cochain complexes of \(R\)-modules and \(\mathbf{Ch}(\mathscr{C})\) for the category of cochain complexes in a suitable given category \(\mathscr{C}\). We use cohomological grading conventions and assume, unless stated otherwise, that the categories under consideration are cocomplete and abelian. We write \([k]=\{1,2,\ldots,k\}\), rather than the alternative convention \(\{0,1,\ldots,k\}\).

\section{Polycomplexes}

Let $C$ be a $\mathbb{Z}^k$-graded $R$-module, that is, we can represent $C$ as a direct sum
\[
	C = \bigoplus_{x_i\in\mathbb{Z}} C^{(x_1,\dots ,x_k)}.
\]
We may also write $C^{(x_1,\dots ,x_k)}$ as  $C^{\boldsymbol{x}}$ where $\boldsymbol{x}\in\mathbb{Z}^k$.  A $\mathbb{Z}^k$-graded homomorphism $\map{f}{C}{B}$ has \emph{degree}  $(d_1, \dots, d_k)$ where each $d_i\in\mathbb{Z}$ if 
\[
	f(C^{(x_1, \dots, x_k)}) \subseteq B^{(x_1 + d_1, \dots, x_k+ d_k)}
\]
for every $(x_1, \dots, x_k)\in\mathbb{Z}^k$. We will say that the degree of $f$ is $d$ if $d_i = d$ for all $i$. For an element $c\in C^{(x_1, \dots, x_k)}$ we say that its \emph{degree} is $(x_1, \dots, x_k)$ and that its \emph{total degree} is $\abs{c} = \sum_{i=1}^kx_i$. We may also write the total degree of $C^{(x_1,\dots ,x_k)} = C^{\boldsymbol{x}}$ as $\abs{\boldsymbol{x}}$, that is $\abs{\boldsymbol{x}} =\sum_{i=1}^kx_i$ .

\begin{definition}
Let $k\ge 1$. A \emph{$k$-polycomplex} $(C, \partial_i)$ is a $\mathbb{Z}^k$-graded $R$-module $C$ equipped with $k$ homomorphisms $\map{\partial_i}{C}{C}$ each with degree $d_i = 1$ and $d_j = 0$ for $j\ne i$, such that
\[
	\partial^2_i = 0
\]
for each $1\le i\le k$, and 
\[
	\partial_i\partial_j + \partial_j\partial_i = 0
\]
for each $i\ne j$. These maps are called the \emph{differentials}. The number $k$ is called the \emph{dimension} of $C$. Since each $\partial_i$ is a differential for the cochain complex situated at $C^{(x_1,\dots, x_{i-1}, \boldsymbol{*}, x_{i+1}, \dots, x_k)}$, we can take the cohomology along each dimension, and we will denote this by $H^*_i(C)$.

\end{definition}

A $1$-polycomplex is just a cochain complex. A $2$-polycomplex is simply a bicomplex given by
\[
\begin{tikzcd}
&\tvdots                                                                                        & \tvdots                                                                     & \tvdots                                                           & \\   
\cdots \arrow{r} & \arrow{r}{\partial_1} C^{(p-1, q+1)} \arrow{u}                                         & \arrow{r}{\partial_1} C^{(p, q+1)} \arrow{u}       & \arrow{r} C^{(p+1, q+1)}  \arrow{u}           &  \cdots \\
\cdots \arrow{r} & \arrow{r}{\partial_1} C^{(p-1, q)} \arrow{u}{\partial_2}     &\arrow{r}[swap]{\partial_1} C^{(p, q)} \arrow{u}[swap]{\partial_2}   &  \arrow{r} C^{(p+1, q)} \arrow{u}[swap]{\partial_2}       & \cdots  \\
 \cdots \arrow{r} & \arrow{r}[swap]{\partial_1} C^{(p-1, q-1)}\arrow{u}{\partial_2}            & \arrow{r}[swap]{\partial_1} C^{(p, q-1)} \arrow{u}{\partial_2}          &\arrow{r} C^{(p+1, q-1)} \arrow{u}[swap]{\partial_2}     & \cdots \\
 & \arrow{u} \tvdots& \arrow{u}\tvdots & \arrow{u}\tvdots & 
\end{tikzcd}
\]
A $3$-polycomplex will be referred to as a \emph{tricomplex} and, momentarily restricting to a non-negative grading for visual simplicity, is a $3$-dimensional grid given by
\[
\begin{tikzcd}[cramped, sep=small]
\ddots &\tvdots & \ddots& \tvdots &\ddots&\tvdots & \\
& C^{(0,1,2)} \ar{rr} \ar{u}\ar{ul}     &                                  \tvdots                                  & C^{(1,1,2)} \ar{rr}\ar{ul}   \ar{u} \ar[from=dd]         &                            \tvdots                                      & C^{(2,1,2)} \ar{u} \ar{r} \ar[from=dd]   \ar{ul} & \mathrlap{\cdots}\tvdots &\\
\ddots&                                      & C^{(0,0,2)} \ar{ul} \ar[crossing over]{rr}   \ar{u}  &                              & C^{(1,0,2)} \ar{ul} \ar[crossing over]{rr} \ar{u}                                      &                                   & C^{(2,0,2)}  \ar{ul}  \ar{u}   \ar{r} & \cdots    \\
&C^{(0,1,1)} \ar{rr} \ar{uu} \ar{ul} &                                                                                  & C^{(1,1,1)} \ar[from = dd] \ar{rr}            &                                    & C^{(2,1,1)} \ar{r}\ar[from=dd]           &       \cdots                                                     \\
\ddots &                                     & C^{(0,0,1)} \ar[crossing over]{rr} \ar{ul} \ar[crossing over]{uu} &                                               & C^{(1,0,1)} \ar[crossing over]{rr} \ar{ul} \ar[crossing over]{uu} &                                   & C^{(2,0,1)} \ar{ul} \ar{uu}    \ar{r} & \cdots          \\
&C^{(0,1,0)} \ar{uu} \ar{rr}\ar{ul} &                                                                                                           & C^{(1,1,0)} \ar{rr} &                                                                                  & C^{(2,1,0)} \ar{r}&                                                       \cdots     \\
 &                                             & C^{(0,0,0)} \ar{ul}{\partial_2} \ar[crossing over, near start]{uu}{\partial_3} \ar[swap]{rr}{\partial_1} &                                               & C^{(1,0,0)} \ar{ul} \ar[crossing over]{uu} \ar{rr} &       & C^{(2,0,0)} \ar{ul} \ar{uu}\ar{r} & \cdots \\
\end{tikzcd}
\]

\begin{lemma}
\label{odd diffs lem}
Let $(C, \partial_i)$ be a $k$-polycomplex and consider $\partial_{i_1}\partial_{i_2}\cdots\partial_{i_q}$ where $q\le k$ is odd and all $\partial_{i_r}$ are distinct, then
\[
	\partial_{i_1}\partial_{i_2}\cdots\partial_{i_q} = \partial_{\sigma^p(i_1)}\partial_{\sigma^p(i_2)}\cdots\partial_{\sigma^p(i_q)}
\]
where $\sigma$ is the cycle $(i_q\,i_{q-1}\cdots i_1)$ and $p\in\mathbb{Z}_{\ge0}$.
\end{lemma}

\begin{proof}
We first prove the simplest non-trivial case. This can be shown directly by applying the anti-commutativity of each pair $\partial_i\partial_j = -\partial_j\partial_i$. So, taking $r, s$ and $t$ pairwise distinct then we have
\begin{align*}
	\partial_r\partial_s\partial_t&=-\partial_r\partial_t\partial_s \\
					&=\partial_t\partial_r\partial_s \\
					&=-\partial_t\partial_s\partial_r\\
					&=\partial_s\partial_t\partial_r.
\end{align*}
Now, when we have the composition of five distinct differentials $\partial_{i_1}\partial_{i_2}\partial_{i_3}\partial_{i_4}\partial_{i_5}$, we can split this into two sub-compositions of three differentials, with a shared differential between them
\begin{center}
\begin{tikzpicture}
\draw (0,0) ellipse (0.8cm and 0.4cm);
\draw (1,0) ellipse (0.8cm and 0.4cm);
\node at (-0.5, 0) {$\partial_{i_1}$};
\node at (0, 0) {$\partial_{i_2}$};
\node at (0.5, 0) {$\partial_{i_3}$};
\node at (1, 0) {$\partial_{i_4}$};
\node at (1.5, 0) {$\partial_{i_5}$};
\end{tikzpicture}
\end{center}
and therefore we can shift $\partial_{i_5}$ to the front by first shifting it to the beginning of the right block of three, and then to the beginning of the left block of three. This will give
\[
	\partial_{i_1}\partial_{i_2}\partial_{i_3}\partial_{i_4}\partial_{i_5} =\partial_{i_1}\partial_{i_2}\partial_{i_5}\partial_{i_3}\partial_{i_4} = \partial_{i_5}\partial_{i_1}\partial_{i_2}\partial_{i_3}\partial_{i_4}.
\]
Now, take an arbitrary integer $q\le k$ and the composition $\partial_{i_1}\partial_{i_2}\cdots\partial_{i_q}$. We want to be able to cover this composition in these overlapping blocks of three differentials
\begin{center}
\begin{tikzpicture}
\draw (0,0) ellipse (0.8cm and 0.4cm);
\draw (1,0) ellipse (0.8cm and 0.4cm);
\draw (2.2,0) ellipse (0.9cm and 0.4cm);
\node at (-0.5, 0) {$\partial_{i_1}$};
\node at (0, 0) {$\partial_{i_2}$};
\node at (0.5, 0) {$\partial_{i_3}$};
\node at (1, 0) {$\cdots$};
\node at (1.5, 0) {$\cdots$};
\node at (2.2, 0) {$\partial_{i_{q-1}}$};
\node at (2.8, 0) {$\partial_{i_q}.$};
\end{tikzpicture}
\end{center}
We can do this by continually adding them from the left. The first block of course covers the first three differentials, and then all subsequent blocks cover an additional two. Therefore any sequence of blocks will always cover an odd number of differentials. Therefore only an odd number of differentials can be covered completely and so $q$ must be odd. We can then perform the same process as for five differentials above and shift the last differential to the front by continually shifting it through each block of three differentials to obtain
\[
	\partial_{i_1}\partial_{i_2}\cdots\partial_{i_q}=\partial_{i_q}\partial_{i_1}\cdots\partial_{i_{q-1}}. 
\]
This is equivalent to applying the permutation $\sigma = (i_q\,i_{q-1}\cdots i_1)$ to the subscripts.

Now we can perform precisely the same process on the new composition \newline$\partial_{i_q}\partial_{i_1}\cdots\partial_{i_{q-1}}$ and obtain
\[
	\partial_{i_q}\partial_{i_1}\cdots\partial_{i_{q-1}} = \partial_{i_{q-1}}\partial_{i_q}\cdots\partial_{i_{q-2}}
\]
and so on for some arbitrary number of applications of $\sigma$, and therefore  
\[
	\partial_{i_1}\partial_{i_2}\cdots\partial_{i_q} = \partial_{\sigma^p(i_1)}\partial_{\sigma^p(i_2)}\cdots\partial_{\sigma^p(i_q)}
\]
for $p\ge0$.
\end{proof}

\begin{corollary}
\label{even diffs cor}
Consider $\partial_{i_1}\partial_{i_2}\cdots\partial_{i_q}$ where $q\le k$ is even and all $\partial_{i_r}$ are distinct, then
\[
	\partial_{i_1}\partial_{i_2}\cdots\partial_{i_q} = (-1)^p\partial_{\sigma^p(i_1)}\partial_{\sigma^p(i_2)}\cdots\partial_{\sigma^p(i_q)}
\]
where $\sigma$ is the cycle $(i_q\,i_{q-1}\cdots i_1)$ and $p\in\mathbb{Z}_{\ge0}$.
\end{corollary}

\begin{proof}
We will prove this by induction on $p$. For the base case of $p= 1$, we observe that since $q$ is even, then $q-1$ is odd, and so applying Lemma~\ref{odd diffs lem} we have
\[
	\partial_{i_1}\partial_{i_2}\cdots\partial_{i_q} = \partial_{i_1}\partial_{i_q}\cdots\partial_{i_{q-1}}.
\]
Then applying anti-commutativity $\partial_{i_1}\partial_{i_q} = -\partial_{i_q}\partial_{i_1}$ we have
\[
	\partial_{i_1}\partial_{i_q}\cdots\partial_{i_{q-1}} = -\partial_{i_q}\partial_{i_1}\cdots\partial_{i_{q-1}}
\]
and we observe that $i_q= \sigma(i_1)$ and $i_{r} = \sigma(i_{r+1})$ for $1\le r<q$. So our assertion is true for the base case. Now, fix some value of $p$ and suppose 
\[
	\partial_{i_1}\partial_{i_2}\cdots\partial_{i_q} = (-1)^p\partial_{\sigma^p(i_1)}\partial_{\sigma^p(i_2)}\cdots\partial_{\sigma^p(i_q)}.
\]
Applying Lemma~\ref{odd diffs lem} and anti-commutativity, like we did for the base case, we get
\[
	\partial_{i_1}\partial_{i_2}\cdots\partial_{i_q} = (-1)^{p+1}\partial_{\sigma^p(i_q)}\partial_{\sigma^p(i_1)}\cdots\partial_{\sigma^p(i_{q-1})}.
\]
But since $i_q= \sigma(i_1)$ and $i_{r} = \sigma(i_{r+1})$ for $1\le r<q$ we therefore have
\[
	\partial_{i_1}\partial_{i_2}\cdots\partial_{i_q} = (-1)^{p+1}\partial_{\sigma^{p+1}(i_1)}\partial_{\sigma^{p+1}(i_2)}\cdots\partial_{\sigma^{p+1}(i_q)}
\] 
and so we are done.
\end{proof}

\begin{proposition}
\label{cycle diffs prop}
Consider $\partial_{i_1}\partial_{i_2}\cdots\partial_{i_q}$ where $q\le k$ and all $\partial_{i_r}$ are distinct, then
\[
	\partial_{i_1}\partial_{i_2}\cdots\partial_{i_q} = (-1)^{p(q+1)}\partial_{\sigma^p(i_1)}\partial_{\sigma^p(i_2)}\cdots\partial_{\sigma^p(i_q)}
\]
where $\sigma$ is the cycle $(i_q\,i_{q-1}\cdots i_1)$ and $p\in\mathbb{Z}_{\ge0}$.
\end{proposition}

\begin{proof}
This is simply the combination of the previous two results. To demonstrate this we need to show that when $q$ is odd then $p(q+1)$ is always even, and when $q$ is even then $p(q+1)$ is even when $p$ is even and odd when $p$ is odd. This can easily be done by checking each case individually. 
\end{proof}

\begin{remark}
Lemma~\ref{odd diffs lem} and Corollary~\ref{even diffs cor} (and by extension Proposition~\ref{cycle diffs prop}) are also true for the cycle $(i_1\,i_2\cdots i_q)$. The proofs can be easily modified to show this. The important take away is that these results hold for any ``clockwise'' or ``anticlockwise'' shifting of the differentials. 
\end{remark}

\begin{definition}
A \emph{morphism of $k$-polycomplexes} or \emph{$k$-cochain map} is a $\mathbb{Z}^k$-graded homomorphism $\map{f}{C}{B}$ of degree $0$ such that 
\[
	f\partial^C_i = \partial^B_if
\]
for all $1\le i\le k$, where $\partial^C_i$ and $\partial^B_i$ are the $i$-th differentials of $C$ and $B$ respectively.
\end{definition}

We will denote the category of {\em $k$-polycomplexes of $R$-modules} by $\pCh{k}$, and the {\em category of $k$-polycomplexes in a category} $\mathscr{C}$ is denoted by $\pChC{k}{C}$. 

In the same way that bicomplexes are equivalent to cochain complexes of cochain complexes~\cite{Wei}, $k$-polycomplexes are cochain complexes of $(k-1)$-polycomplexes. We will prove this statement rigorously.
\begin{proposition}
\label{cat equiv}
 $\pChC{k}{C}$ and  $\boldsymbol{Ch}(\pChC{k-1}{C})$ are isomorphic as categories. 
\end{proposition}

\begin{proof}
Take $C\in\pChC{k}{C}$ and consider the differential $\partial_k$. This differential can be considered as a map between the $(k-1)$-polycomplexes 
\[
\begin{tikzcd}
\cdots\ar{r} & C^{(\boldsymbol{*}, n-1)}\ar{r}{\partial_k} & C^{(\boldsymbol{*}, n)}\ar{r}{\partial_k} & C^{(\boldsymbol{*}, n+1)}\ar{r} & \cdots
\end{tikzcd}
\]
However, by definition for all $i\ne k$ we have
\[
	\partial_k\partial_i = -\partial_i\partial_k
\]
and so in its current form $\partial_k$ isn't the differential of a cochain complex of $(k-1)$-polycomplexes since it is necessary for any differential in $\chC{C}$ to be a morphism in $\mathscr{C}$. However, defining 
$\map{\delta_k^{(\boldsymbol{p}, n)}}{C^{(\boldsymbol{p}, n)}}{C^{(\boldsymbol{p}, n+1)}}$ where $\boldsymbol{p}\in\mathbb{Z}^{k-1}$ by
\[
	\delta_k^{(\boldsymbol{p}, n)} = (-1)^{\abs{\boldsymbol{p}}}\partial_k^{(\boldsymbol{p}, n)}
\]
then in this case we have
\[
	\delta_k\partial_i = \partial_i\delta_k
\]
for all $i\ne k$ and therefore $\delta_k$ is a morphism of $(k-1)$-polycomplexes. In particular, since
\[
	{\delta_k^{(\boldsymbol{p}, n)}}^2 = (-1)^{2\abs{\boldsymbol{p}}}{\partial_k^{(\boldsymbol{p}, n)}}^2 = 0
\]
for all $\boldsymbol{p}$ and $n$ then $\delta_k^2 = 0$ and so $\delta_k$ is a differential. That is,
\[
\begin{tikzcd}
\cdots\ar{r} & C^{(\boldsymbol{*}, n-1)}\ar{r}{\delta_k} & C^{(\boldsymbol{*}, n)}\ar{r}{\delta_k} & C^{(\boldsymbol{*}, n+1)}\ar{r} & \cdots
\end{tikzcd}
\] 
is a cochain complex of $(k-1)$-polycomplexes. 

Now, note that for a morphism $\map{f}{C}{B}$ of $k$-polycomplexes we have
\begin{align*}
	f^{(\boldsymbol{p}, n)}{\partial_k^C}^{(\boldsymbol{p}, n)} = {\partial_k^B}^{(\boldsymbol{p}, n)}f^{(\boldsymbol{p}, n)} & \Leftrightarrow f^{(\boldsymbol{p}, n)}(-1)^{\abs{\boldsymbol{p}}}{\partial_k^C}^{(\boldsymbol{p}, n)} = (-1)^{\abs{\boldsymbol{p}}}{\delta_k^B}^{(\boldsymbol{p}, n)}f^{(\boldsymbol{p}, n)}\\
		& \Leftrightarrow f^{(\boldsymbol{p}, n)}{\delta_k^C}^{(\boldsymbol{p}, n)} = {\delta_k^B}^{(\boldsymbol{p}, n)}f^{(\boldsymbol{p}, n)}
\end{align*}
that is, $f\partial_k^C = \partial^B_kf\Leftrightarrow f\delta_k^C = \delta^B_kf$. Therefore the morphisms in $\pChC{k}{C}$ are identical to the morphisms in $\boldsymbol{Ch}(\pChC{k-1}{C})$. So we can define a functor $\map{\mathcal{F}}{\pChC{k}{C}}{\boldsymbol{Ch}(\pChC{k-1}{C})}$ sending the $k$-polycomplex $C$ to the cochain complex
\[
\begin{tikzcd}
\cdots\ar{r} & C^{(\boldsymbol{*}, n-1)}\ar{r}{\delta_k} & C^{(\boldsymbol{*}, n)}\ar{r}{\delta_k} & C^{(\boldsymbol{*}, n+1)}\ar{r} & \cdots
\end{tikzcd}
\] 
and the identity on morphisms. 

We can define an inverse functor $\map{\mathcal{G}}{\boldsymbol{Ch}(\pChC{k-1}{C})}{\pChC{k}{C}}$. Take a cochain complex of $(k-1)$-polycomplexes 
\[
\begin{tikzcd}
\cdots\ar{r} & C^{n-1}\ar{r}{\delta} & C^n\ar{r}{\delta} & C^{n+1}\ar{r} & \cdots
\end{tikzcd}
\] 
where each $C^n$ has differentials $\partial_i^n$ for $1\le i \le k-1$. The differential $\delta$ is of course a morphism of $(k-1)$-polycomplexes and therefore we have
\[
	\delta\partial_i^n = \partial_i^{n+1}\delta
\]
for each $i$ and $n$. Now, defining $\partial_k$ by
\[
	\partial_k^{(\boldsymbol{p}, n)} = (-1)^{\abs{\boldsymbol{p}}}\delta_k^{(\boldsymbol{p}, n)}
\]
then similar as before this gives
\[
	\partial_k\partial_i^n = -\partial_i^{n+1}\partial_k
\]
and $\partial_k^2 =0$. Setting $\partial_i$ to be the family $\{\partial_i^n\}_{n\in\mathbb{Z}}$ for $1\le i\le k-1$ we see $\partial_i$ for $1\le i\le k$ are differentials on the $\mathbb{Z}^k$-graded object $C^{\boldsymbol{*}}$, and therefore $C^{\boldsymbol{*}}$ is a $k$-polycomplex. By the same reasoning as before the mapping of morphisms for $\mathcal{G}$ is the identity. 

It is easy to see that $\mathcal{F}\circ\mathcal{G} = \boldsymbol{1}_{\boldsymbol{Ch}(\pChC{k-1}{C})}$ and $\mathcal{G}\circ\mathcal{F} = \boldsymbol{1}_{\pChC{k}{C}}$. Therefore $\pChC{k}{C}$ and $\boldsymbol{Ch}(\pChC{k-1}{C})$ are isomorphic as categories.
\end{proof}

Each $(k-1)$-polycomplex $C$ can be embedded into a $k$-polycomplex by simply equipping $C$ with the $k$-th differential $\partial_k = 0$. This makes $\pChC{k-1}{C}$ a full subcategory of $\pChC{k}{C}$. Therefore we have a sequence of full subcategories
\[
	\boldsymbol{Ch}(\mathscr{C}) \subset \pChC{2}{C} \subset \pChC{3}{C}\subset \dots
\] 

We can also extract the lower dimensional polycomplexes from a $k$-polycomplex, which we define as follows.

\begin{definition}
Let $C\in\pChC{k}{C}$ where $k\ge 2$ then the \emph{extraction functor} $\map{\mathcal{E}^{\rho}_{\delta}}{\pChC{k}{C}}{\pChC{k - \abs{\delta}}{C}}$ is the functor sending $C$ to the $(k-\abs{\delta})$-polycomplex in $C$ such that $y_{\delta_i} = \rho_i$. 
\end{definition}

\begin{example}
Consider a non-negatively graded tricomplex $C$. Then $\mathcal{E}^{2}_{3}$ is the bicomplex where $y_3 = 2$, which is given by
\[
\begin{tikzcd}
\tvdots                                                                                        & \tvdots                                                                     & \tvdots                                                           & \\   
 \arrow{r}{\partial_1} C^{(0, 2, 2)} \arrow{u}                                         & \arrow{r}{\partial_1} C^{(1, 2, 2)} \arrow{u}       & \arrow{r} C^{(2, 2, 2)}  \arrow{u}           &  \cdots \\
 \arrow{r}{\partial_1} C^{(0, 1, 2)} \arrow{u}{\partial_2}     &\arrow{r}[swap]{\partial_1} C^{(1, 1, 2)} \arrow{u}[swap]{\partial_2}   &  \arrow{r}C^{(2, 1, 2)} \arrow{u}[swap]{\partial_2}       & \cdots  \\
 \arrow{r}[swap]{\partial_1} C^{(0, 0, 2)}\arrow{u}{\partial_2}            & \arrow{r}[swap]{\partial_1} C^{(1, 0, 2)} \arrow{u}{\partial_2}          &\arrow{r} C^{(2, 0, 2)} \arrow{u}[swap]{\partial_2}     & \cdots
\end{tikzcd}
\]
and $\mathcal{E}^{21}_{13}$ is the cochain complex such that $y_1 = 2$ and $y_3 = 1$, which is given by
\[
\begin{tikzcd}
 C^{(2, 0, 1)}\ar{r}{\partial_2} & C^{(2, 1, 1)}\ar{r}{\partial_2} & C^{(2, 2, 1)}\ar{r} & \cdots
\end{tikzcd}
\] 
So $\delta$ represents the dimensions and differentials that are being deleted from $C$, and $\rho$ indicates which ``slice'' of the deleted dimensions remains. 
\end{example}

\begin{proposition}
If $\mathscr{C}$ is a closed symmetric monoidal Grothendieck category, then so is $\pChC{k}{C}$. 
\end{proposition}

\begin{proof}
First we observe that if $\mathscr{C}$ is a closed symmetric monoidal Grothendieck category, then so is $\chC{C}$~\cite{GarJ}. Given $\mathscr{C}$ then the closed symmetric monoidal structure of $\chC{C}$ is given by the tensor product $C\otimes B$ with components
\[
	(C\otimes B)^n = \bigoplus_{p+q=n} C^p\otimes_{\mathscr{C}} B^q
\]
and the differential $\partial^{C\otimes B}$ is
\[
	\partial^{C\otimes B} = \partial^C\otimes_{\mathscr{C}}\boldsymbol{1}_B + \boldsymbol{1}_C\otimes_{\mathscr{C}}\partial^B.
\] 
The internal hom, denoted $\mbox{hom}(C, B)$, is given by
\[
	\mbox{hom}(C, B)^n = \prod_{p\in\mathbb{Z}}\Hom{\mathscr{C}}{C^p}{B^{p+n}}.
\]
By definition $\boldsymbol{pCh}^1(\mathscr{C}) = \chC{C}$, and by Proposition~\ref{cat equiv} we have
\[	
	\pChC{k}{C} = \boldsymbol{Ch}(\pChC{k-1}{C}). 
\]
So, assuming that $\pChC{k-1}{C}$ is a closed symmetric monoidal Grothendieck category, then so is $\pChC{k}{C}$. Therefore it follows immediately that $\pChC{k}{C}$ is a closed symmetric monoidal Grothendieck category for all $k\ge1 $ by induction. 

In particular since \(R\text{-}\mathbf{mod}\) is a closed symmetric monoidal Grothendieck category so is $\pCh{k}$. 
\end{proof}

\begin{remark}
The proof that $\chC{C}$ is Grothendieck when $\mathscr{C}$ is Grothendieck~\cite{AlGar} argues that limits and colimits are taken dimensionwise and so they are preserved into $\chC{C}$, making no reference to any other properties of a Grothendieck category. In other words it is also true that if a category $\mathscr{C}$ is cocomplete, then $\chC{C}$ is also cocomplete. It's of course well known that if $\mathscr{C}$ is abelian then so is $\chC{C}$~\cite{Wei}. We could therefore safely replace ``Grothendieck'' with ``cocomplete abelian'' in all places where it is mentioned in the proof above, since these are the only properties related to a Grothendieck category that are actually needed for constructing the tensor product and the differential of the tensor product in $\pChC{k}{C}$. Or in other words the above proof can serve as a proof that if $\mathscr{C}$ is cocomplete abelian then so is $\pChC{k}{C}$.
\end{remark}

We will now go into explicit details about the monoidal structure of the category $\pChC{k}{C}$. Since $\pChC{k}{C} = \boldsymbol{Ch}(\pChC{k-1}{C})$ for $C, B\in\pChC{k}{C}$ we have that  $C\otimes B$ is given by 
\[
	(C\otimes B)^n = \bigoplus_{p+q=n} C^p\otimes_{k-1} B^q
\]
where $\otimes_{k-1}$ is the tensor product in $\pChC{k-1}{C}$. However, because $C^p, B^q\in \pChC{k-1}{C} = \boldsymbol{Ch}(\pChC{k-2}{C})$ then $C^p\otimes_{k-1} B^q$ is the tensor product complex in $\pChC{k-1}{C}$ given by
\[
	(C^p\otimes_{k-1} B^q)^m = \bigoplus_{r + s = m} C^{(r, p)} \otimes_{k-2} B^{(s, q)} 
\]
and so we can rewrite $(C\otimes B)^n$ as
\[
	(C\otimes B)^{(n, m)} =  \bigoplus_{p+q=n}\bigoplus_{r + s = m} C^{(r, p)} \otimes_{k-2} B^{(s, q)}.
\]
We can iterate this process $k$ times until we express the tensor product in terms of objects in $\pChC{0}{C}$, or $\mathscr{C}$ in other words, and so we can express $(C\otimes B)^n$ as
\[
	(C\otimes B)^{(n_1, n_2, \dots, n_k)} = \bigoplus_{p_1+q_1=n_1}\bigoplus_{p_2 + q_2 = n_2}\dots \bigoplus_{p_k+q_k = n_k}C^{(p_1, p_2, \dots, p_k)}\otimes_{\mathscr{C}} B^{(q_1, q_2,\dots, q_k)}.
\]
Tidying up this notation we can write
\[
	(C\otimes B)^{\boldsymbol{n}} = \bigoplus_{\boldsymbol{p}+\boldsymbol{q} = \boldsymbol{n}}C^{\boldsymbol{p}}\otimes_{\mathscr{C}} B^{\boldsymbol{q}}
\]
where $\boldsymbol{n},\boldsymbol{p},\boldsymbol{q}\in\mathbb{Z}^k$. The differential of $C\otimes B$ is
\[
	\partial^{C\otimes B} = \partial^C\otimes\boldsymbol{1}_B + \boldsymbol{1}_C\otimes\partial^B.
\] 
However $\partial^C$ and $\partial^B$ are both families of differentials $\{\partial^C_i\}$ and $\{\partial^B_i\}$ respectively for $1\le i\le k$. Therefore $\partial^{C\otimes B}$ is also a family of differentials given by
\[
	\partial^{C\otimes B}_i = \partial^C_i\otimes\boldsymbol{1}_B + \boldsymbol{1}_C\otimes\partial^B_i
\]
for $1\le i \le k$. We can see that this is the standard monoidal structure on the category of bicomplexes (cf.~\cite{MuRo}). When $\mathscr{C} =R\text{-}\mathbf{mod}$ then when applying the tensor product differential to particular elements, we employ the Koszul sign rule with respect to the total degree, and therefore
\[
	\partial^{C\otimes B}_i(c\otimes b) = \partial^C_i(c)\otimes b + (-1)^{\abs{c}}c\otimes\partial^{B}_i(b)
\]
for all $c\in C$ and $b\in B$.

\section{The partialisation functors}

As is well known, for bicomplexes (of objects in a cocomplete category) it is possible to define the total complex, and is, in simple terms, done by combining the two indices representing the bigrading into a single index. This process defines a totalisation functor from the category of bicomplexes to the category of cochain complexes. However, for higher complexes we can generalise this concept and combine any number of indices and in various different combinations that almost always results in a $k$-polycomplex where $k\ge 2$. In effect we are partially totalising the polycomplex, giving rise to partialisation functors. In this section we will define these partialisation functors and explore some of their basic properties.  

\begin{definition}
Let $C$ be a $k$-polycomplex for $k\ge 2$. Then the \emph{total complex of $C$} is the cochain complex $(\mathcal{T}(C), d)$ given by
\[
	\mathcal{T}(C)^n = \bigoplus_{\abs{\boldsymbol{x}}= n}C^{\boldsymbol{x}}
\]
and the differential $\map{d}{\mathcal{T}(C)}{\mathcal{T}(C)}$ is given by $d = \sum_{i=1}^k \partial_i$.
\end{definition}

This construction defines the \emph{totalisation functor} $\map{\mathcal{T}}{\pChC{k}{C}}{\boldsymbol{Ch}(\mathscr{C})}$ (sometimes written $\mathcal{T}_k$) sending a $k$-polycomplex to its total complex and the $k$-cochain map $\map{f}{C}{B}$ to the cochain map $\map{\mathcal{T}(f)}{\mathcal{T}(C)}{\mathcal{T}(B)}$ defined by
\[
	\mathcal{T}(f)^n  = \sum_{\abs{\boldsymbol{x}} = n}f^{\boldsymbol{x}}
\]
where $\map{f^{\boldsymbol{x}}}{C^{\boldsymbol{x}}}{B^{\boldsymbol{x}}}$. A sequence
\[
\begin{tikzcd}
C\ar{r}{f} & B\ar{r}{g} & D
\end{tikzcd}
\]
of polycomplexes is short exact if and only if each
\[
\begin{tikzcd}
C^{\boldsymbol{x}}\ar{r}{f^{\boldsymbol{x}}} & B^{\boldsymbol{x}}\ar{r}{g^{\boldsymbol{x}}} & D^{\boldsymbol{x}}
\end{tikzcd}
\]
is short exact for all $\boldsymbol{x}\in\mathbb{Z}^k$. In a cocomplete abelian category 
\[
\begin{tikzcd}
\mathcal{T}(C)\ar{r}{\mathcal{T}(f)} & \mathcal{T}(B)\ar{r}{\mathcal{T}(g)} & \mathcal{T}(D)
\end{tikzcd}
\]
this sequence is right exact, since $\mathcal{T}$ is constructed using the direct sum, i.e the coproduct of an abelian category, and coproducts are right exact in a cocomplete abelian category. For the sequence to be exact we additionally require the AB4 axiom to be satisfied, that is, that the coproduct of a family of monomorphisms is a monomorphism. In AB4 categories the coproduct is exact, and this would imply that $\mathcal{T}$ is exact as well. Since \(R\text{-}\mathbf{mod}\) is Grothendieck then in particular it satisfies AB4, and therefore $\map{\mathcal{T}}{\pCh{k}}{\mathbf{Ch}}$ is exact. 
\newline
\newline
We use the total complex to introduce a notion of quasi-isomorphism of polycomplexes as follows.
\begin{definition}
Let $C, D \in \pChC{k}{C}$, then we say that $C$ and $D$ are \emph{quasi-isomorphic as polycomplexes}, written $C\simeq D$, if $\mathcal{T}(C)$ and $\mathcal{T}(D)$ are quasi-isomorphic as cochain complexes. 
\end{definition}

\begin{definition}
Let $C\in\pChC{k}{C}$ and index $C$ by $C^{\boldsymbol{y}}$. Let $\emptyset\ne\tau\subseteq [k]$, and $\upsilon = [k]\setminus\tau$. Set $\boldsymbol{y}_{\tau} = (y_i)_{i\in\tau}$ and $\boldsymbol{y}_{\upsilon} = (y_i)_{i\in\upsilon}$, that is $\boldsymbol{y}_{\tau}$ and $\boldsymbol{y}_{\upsilon}$ are the tuples containing the indices from $\tau$ and $\upsilon$ respectively. Then the \emph{partialisation functor} $\map{\mathcal{P}_{\tau}}{\pChC{k}{C}}{\pChC{k-\abs{\tau} + 1}{C}}$ is the functor sending $C$ to the $(k-\abs{\tau} + 1)$-polycomplex defined by
\[
	\mathcal{P}_{\tau}(C)^{\boldsymbol{x}} = \bigoplus_{\substack{ \boldsymbol{y}_{\upsilon} = \tilde{\boldsymbol{x}}\\ \abs{\boldsymbol{y}_{\tau}} = x_1}}C^{\boldsymbol{y}}
\]
where $\tilde{\boldsymbol{x}} = (x_{2},\dots, x_{k-\abs{\tau} + 1})$. The differentials of $\mathcal{P}_{\tau}(C)$ are $d_1 = \sum_{j\in\tau}\partial_j$ and $d_i = \partial_{\upsilon_i}$ for $2\le i\le k - \abs{\tau} + 1$. The $k$-cochain map $\map{f}{C}{B}$ is sent to the $(k-\abs{\tau} + 1)$-cochain map $\mathcal{P}_{\tau}(f)$ defined pointwise by
\[
	\mathcal{P}_{\tau}(f)^{\boldsymbol{x}} = \sum_{\substack{ \boldsymbol{y}_{\upsilon} = \tilde{\boldsymbol{x}}\\ \abs{\boldsymbol{y}_{\tau}} = x_1}}f^{\boldsymbol{y}}.
\]
We say that the indices and differentials represented by $\tau$ have been \emph{totalised}. Partialisation functors with $1\le\abs{\tau} \le k-1$ are called \emph{proper} partialisation functors. If $\tau = [k]$ then $\mathcal{P}_{[k]} = \mathcal{T}_k$ and if $\abs{\tau} = 1$ then $\mathcal{P}_{\tau}$ is a reordering of indices. We sometimes say that $\map{\mathcal{P}_{\tau}}{\pChC{k}{C}}{\pChC{k-\abs{\tau} + 1}{C}}$ is a \emph{$k$-partialisation functor} to emphasise that the domain of $\mathcal{P}_{\tau}$ is $\pChC{k}{C}$.
\end{definition}

This definition of $\mathcal{P}_{\tau}$ is quite verbose, but in simple terms $\mathcal{P}_{\tau}$ combines all the indices from $\tau$ into the first component of the new polycomplex, while keeping the remaining indices unchanged. We will look at the partialisation functors for tricomplexes as an example to provide more intuition for the general definition.

\begin{example}
Consider a non-negatively graded tricomplex $C$.
\[
\begin{tikzcd}[cramped, sep=small]
\ddots &\tvdots & \ddots& \tvdots &\ddots&\tvdots & \\
& C^{(0,1,2)} \ar{rr} \ar{u}\ar{ul}     &                                  \tvdots                                  & C^{(1,1,2)} \ar{rr}\ar{ul}   \ar{u} \ar[from=dd]         &                            \tvdots                                      & C^{(2,1,2)} \ar{u} \ar{r} \ar[from=dd]   \ar{ul} & \mathrlap{\cdots}\tvdots &\\
\ddots&                                      & C^{(0,0,2)} \ar{ul} \ar[crossing over]{rr}   \ar{u}  &                              & C^{(1,0,2)} \ar{ul} \ar[crossing over]{rr} \ar{u}                                      &                                   & C^{(2,0,2)}  \ar{ul}  \ar{u}   \ar{r} & \cdots    \\
&C^{(0,1,1)} \ar{rr} \ar{uu} \ar{ul} &                                                                                  & C^{(1,1,1)} \ar[from = dd] \ar{rr}            &                                    & C^{(2,1,1)} \ar{r}\ar[from=dd]           &       \cdots                                                     \\
\ddots &                                     & C^{(0,0,1)} \ar[crossing over]{rr} \ar{ul} \ar[crossing over]{uu} &                                               & C^{(1,0,1)} \ar[crossing over]{rr} \ar{ul} \ar[crossing over]{uu} &                                   & C^{(2,0,1)} \ar{ul} \ar{uu}    \ar{r} & \cdots          \\
&C^{(0,1,0)} \ar{uu} \ar{rr}\ar{ul} &                                                                                                           & C^{(1,1,0)} \ar{rr} &                                                                                  & C^{(2,1,0)} \ar{r}&                                                       \cdots     \\
 &                                             & C^{(0,0,0)} \ar{ul}{\partial_2} \ar[crossing over, near start]{uu}{\partial_3} \ar[swap]{rr}{\partial_1} &                                               & C^{(1,0,0)} \ar{ul} \ar[crossing over]{uu} \ar{rr} &       & C^{(2,0,0)} \ar{ul} \ar{uu}\ar{r} & \cdots \\
\end{tikzcd}
\]
Let $\map{\mathcal{P}_{12}}{\pChC{3}{C}}{\pChC{2}{C}}$ be a $3$-partialisation functor. So, $\tau = \{1, 2\}$, $\upsilon = \{3\}$ and $\tilde{\boldsymbol{x}} = x_2$. Therefore the components of $\mathcal{P}_{12}(C)$ are given by
\[
	\mathcal{P}_{12}(C)^{(x_1, x_2)} = \bigoplus_{\substack{y_3 = x_2 \\ y_1 + y_2 = x_1}}C^{(y_1, y_2, y_3)}
\]
and the differentials are $d_1 = \partial_1 + \partial_2$ and $d_2 = \partial_3$. This results in the following bicomplex
\[
\begin{tikzcd}
\tvdots                                                                                        & \tvdots                                                                     & \tvdots                                                           & \\   
 \arrow{r}{\partial_1+ \partial_2} C^{(0, 0, 2)} \arrow{u}                                         & \arrow{r}{\partial_1+ \partial_2} C^{(0, 1, 2)}\oplus C^{(1, 0, 2)} \arrow{u}       & \arrow{r} C^{(0, 2, 2)}\oplus C^{(1, 1, 2)}\oplus C^{(2, 0, 2)}  \arrow{u}           &  \cdots \\
 \arrow{r}{\partial_1+ \partial_2} C^{(0, 0, 1)} \arrow{u}{\partial_3}     &\arrow{r}[swap]{\partial_1+ \partial_2} C^{(0, 1, 1)}\oplus C^{(1, 0, 1)} \arrow{u}[swap]{\partial_3}   &  \arrow{r}C^{(0, 2, 1)}\oplus C^{(1, 1, 1)}\oplus C^{(2, 0, 1)} \arrow{u}[swap]{\partial_3}       & \cdots  \\
 \arrow{r}[swap]{\partial_1+ \partial_2} C^{(0, 0, 0)}\arrow{u}{\partial_3}            & \arrow{r}[swap]{\partial_1+ \partial_2} C^{(0, 1, 0)}\oplus C^{(1, 0, 0)} \arrow{u}{\partial_3}          &\arrow{r} C^{(0, 2, 0)}\oplus C^{(1, 1, 0)}\oplus C^{(2, 0, 0)} \arrow{u}[swap]{\partial_3}     & \cdots
\end{tikzcd}
\]
Similarly the partialisation functor $\map{\mathcal{P}_{13}}{\pChC{3}{C}}{\pChC{2}{C}}$ produces the bicomplex
\[
\begin{tikzcd}
\tvdots                                                                                        & \tvdots                                                                     & \tvdots                                                           & \\   
 \arrow{r}{\partial_1+ \partial_3} C^{(0, 2, 0)} \arrow{u}                                         & \arrow{r}{\partial_1+ \partial_3} C^{(0, 2, 1)}\oplus C^{(1, 2, 0)} \arrow{u}       & \arrow{r} C^{(0, 2, 2)}\oplus C^{(1, 2, 1)}\oplus C^{(2, 2, 0)}  \arrow{u}           &  \cdots \\
 \arrow{r}{\partial_1+ \partial_3} C^{(0, 1, 0)} \arrow{u}{\partial_2}     &\arrow{r}[swap]{\partial_1+ \partial_3} C^{(0, 1, 1)}\oplus C^{(1, 1, 0)} \arrow{u}[swap]{\partial_2}   &  \arrow{r}C^{(0, 1, 2)}\oplus C^{(1, 1, 1)}\oplus C^{(2, 1, 0)} \arrow{u}[swap]{\partial_2}       & \cdots  \\
 \arrow{r}[swap]{\partial_1+ \partial_3} C^{(0, 0, 0)}\arrow{u}{\partial_2}            & \arrow{r}[swap]{\partial_1+ \partial_3} C^{(0, 0, 1)}\oplus C^{(1, 0, 0)} \arrow{u}{\partial_2}          &\arrow{r} C^{(0, 0, 2)}\oplus C^{(1, 0, 1)}\oplus C^{(2, 0, 0)} \arrow{u}[swap]{\partial_2}     & \cdots
\end{tikzcd}
\]
and $\map{\mathcal{P}_{23}}{\pChC{3}{C}}{\pChC{2}{C}}$ produces 
\[
\begin{tikzcd}
\tvdots                                                                                        & \tvdots                                                                     & \tvdots                                                           & \\   
 \arrow{r}{\partial_2+ \partial_3} C^{(2, 0, 0)} \arrow{u}                                         & \arrow{r}{\partial_2+ \partial_3} C^{(2, 0, 1)}\oplus C^{(2, 1, 0)} \arrow{u}       & \arrow{r} C^{(2, 0, 2)}\oplus C^{(2, 1, 1)}\oplus C^{(2, 2, 0)}  \arrow{u}           &  \cdots \\
 \arrow{r}{\partial_2+ \partial_3} C^{(1, 0, 0)} \arrow{u}{\partial_1}     &\arrow{r}[swap]{\partial_2+ \partial_3} C^{(1, 0, 1)}\oplus C^{(1, 1, 0)} \arrow{u}[swap]{\partial_1}   &  \arrow{r}C^{(1, 0, 2)}\oplus C^{(1, 1, 1)}\oplus C^{(1, 2, 0)} \arrow{u}[swap]{\partial_1}       & \cdots  \\
 \arrow{r}[swap]{\partial_2+ \partial_3} C^{(0, 0, 0)}\arrow{u}{\partial_1}            & \arrow{r}[swap]{\partial_2+ \partial_3} C^{(0, 0, 1)}\oplus C^{(0, 1, 0)} \arrow{u}{\partial_1}          &\arrow{r} C^{(0, 0, 2)}\oplus C^{(0, 1, 1)}\oplus C^{(0, 2, 0)} \arrow{u}[swap]{\partial_1}     & \cdots
\end{tikzcd}
\]
Since the direct sum is commutative then $\mathcal{P}_{ij} = \mathcal{P}_{ji}$ for $3$-partialisation functors. And so the only proper $3$-partialisation functors are $\mathcal{P}_{12}, \mathcal{P}_{13}$ and $\mathcal{P}_{23}$.
\end{example}

\begin{example}
The identity functor $\map{\mbox{id}_{\pChC{k}{C}}}{\pChC{k}{C}}{\pChC{k}{C}}$ is a partialisation functor, specifically the partialisation functor with $\tau = \{1\}$. 
\end{example}

\begin{remark}Note that the choice of the first index being the one to which the totalised indices are sent is arbitrary. Different choices result in non-isomorphic polycomplexes, however since the total degree of $\mathcal{P}_{\tau}(C)^{\boldsymbol{x}}$ is $\sum_{i=1}^k x_i$ by definition then it is independent of the choice of index. Therefore all choices result in the same total complex (or more precisely total complexes that are canonically isomorphic as cochain complexes). In practice a different choice results in polycomplexes with components of the same degree permutated in some way. All possible permutations can be generated by choosing different indices to totalise to and allowing for any order of indices in $\tau$. Since they all result in the same total complex, we will use the simplest choice, which is totalising to the first index, and $\tau$ being in numerical order. 
\end{remark}

For the same reason as discussed above for the totalisation functor, the partialisation functor is right exact when the underlying category is cocomplete abelian, exact when AB4 is satisfied, and therefore exact for any Grothendieck category. In particular $\map{\mathcal{P}_{\tau}}{\pCh{k}}{\pCh{k + 1 - \abs{\tau}}}$ is exact. 

\begin{proposition} 
\label{part pres tot}
The partialisation functors preserve the total complex, in the sense that there is a canonical isomorphism of cochain complexes 
$$\mathcal{T}_k(C) \simeq \mathcal{T}_{k - \abs{\tau} + 1}\mathcal{P}_{\tau}(C).$$
for every $C\in\pChC{k}{C}$.
\end{proposition}

\begin{proof}
Let $C\in\pChC{k}{C}$, then
\begin{align*}
	\mathcal{T}_{k - \abs{\tau} + 1}(\mathcal{P}_{\tau}(C))^n&= \bigoplus_{\abs{\boldsymbol{x}} = n}\mathcal{P}_{\tau}(C)^{\boldsymbol{x}}\\
						& = \bigoplus_{\abs{\boldsymbol{x}} = n}\bigoplus_{\substack{ \boldsymbol{y}_{\upsilon} = \tilde{\boldsymbol{x}}\\ \abs{\boldsymbol{y}_{\tau}} = x_1}}C^{\boldsymbol{y}}.
\end{align*}
However
\[
	\abs{\boldsymbol{x}} = \sum_{i=1}^{k-\abs{\tau} + 1}x_i = x_1 +\sum_{i=2}^{k-\abs{\tau} + 1}x_i 
			 = \sum_{i\in\tau}y_i + \sum_{i\in\upsilon}y_i 
			 = \sum_{i=1}^k y_i = \abs{\boldsymbol{y}} 
\]
and therefore 
\[
	\mathcal{T}_{k - \abs{\tau} + 1}(\mathcal{P}_{\tau}(C))^n = \bigoplus_{\abs{\boldsymbol{y}} = n}C^{\boldsymbol{y}} = \mathcal{T}_k(C)^n.
\]
By the same reasoning, for a $k$-cochain map $\map{f}{C}{B}$ we have 
\[
	\mathcal{T}_k(f)^n = \mathcal{T}_{k - \abs{\tau} + 1}(\mathcal{P}_{\tau}(f))^n.
\]
Similarly the differential $\delta$ of $\mathcal{T}_{k - \abs{\tau} + 1}(\mathcal{P}_{\tau}(C))$ is 
\[
	\delta = \sum_{i=1}^{k-\abs{\tau} + 1}d_i = d_1 + \sum_{i=2}^{k-\abs{\tau} + 1}d_i = \sum_{i\in\tau}\partial_i + \sum_{i\in\upsilon}\partial_i =\sum_{i=1}^k\partial_i
\]
where $d_i$ and $\partial_i$ are the differentials of $\mathcal{P}_{\tau}(C)$ and $C$ respectively. This is the differential of $\mathcal{T}_k(C)$. Therefore the cochain complexes $\mathcal{T}_k(C)$ and $\mathcal{T}_{k - \abs{\tau} + 1}\mathcal{P}_{\tau}(C)$ are isomorphic.
\end{proof} 

\begin{remark}
For the remainder of this section we will abuse notation slightly by writing that certain functors are $=$ to one another, when what we really mean is that there's a canonical isomorphism between the resulting polycomplexes. 
\end{remark}

We want to know when successively partialising might result in totalisation. Before we do that it's useful to be explicit about the kind of sequences of partialisation functors that are possible. Suppose we have a sequence of partialisations
\[
	\mathcal{P}_{\tau_m}\mathcal{P}_{\tau_{m-1}}\cdots\mathcal{P}_{\tau_1}
\]
and suppose that $\mathcal{P}_{\tau_i} = \mathcal{T}$ for some $1\le i \le m-1$. Then this would mean that all subsequent partialisations $\mathcal{P}_{\tau_{i+1}}, \mathcal{P}_{\tau_{i+2}}, \dots, \mathcal{P}_{\tau_{m}}$ would have $\abs{\tau_{j}} = 1$, since 
\[
	\mathcal{P}_{\tau_i}\mathcal{P}_{\tau_{i-1}}\cdots\mathcal{P}_{\tau_1}(C) = \mathcal{T}(\mathcal{P}_{\tau_{i-1}}\cdots\mathcal{P}_{\tau_1}(C))
\]
and is therefore a cochain complex. Meaning that $\mathcal{P}_{\tau_j} = \mbox{id}_{\boldsymbol{Ch}(\mathscr{C})}$ for each $i+1\le j \le m$. So we can write 
\[
	\mathcal{P}_{\tau_m}\mathcal{P}_{\tau_{m-1}}\cdots\mathcal{P}_{\tau_1} = \mathcal{T}\mathcal{P}_{\tau_{i-1}}\mathcal{P}_{\tau_{i-2}}\cdots\mathcal{P}_{\tau_1}.
\]
Alternatively, if we have that $\abs{\tau_i} = 1$ for some $\mathcal{P}_{\tau_i}$ then there are several possible scenarios. If there are no totalisations within the sequence, or there is a totalisation functor but $\mathcal{P}_{\tau_i}$ appears before it in the sequence, then $\mathcal{P}_{\tau_i}$ is an improper partialisation representing an index reordering. However, if $\mathcal{P}_{\tau_i}$ appears after a totalisation functor then it acts exactly as above and is the identity on the resulting cochain complex and can be removed from the sequence. It also could be the case that we have identity functors arbitrarily placed within the sequence, that would of course be superfluous and they could be safely removed.

All this is to say that for any sequence of partialisation functors, if a totalisation functor exists within the sequence then we can write it in such a way that the totalisation appears as the final functor and any superfluous identity functors ahead of it can be removed. And of course any identity functors appearing in any part of the sequence can also be removed. It is desirable for a sequence of partialisation functors to not contain any superfluous identity functors, and we formalise this notion in the following definition.
\begin{definition}
Let $\mathcal{P}_{\tau_m}\mathcal{P}_{\tau_{m-1}}\cdots\mathcal{P}_{\tau_1}$ be a sequence of partialisation functors. Then we say that the sequence is \emph{reduced} if there are no superfluous identity functors anywhere in the sequence. 
\end{definition}

\noindent The above discussion immediately implies the following result.

\begin{proposition}
\label{not reduced}
If for a sequence $\mathcal{P}_{\tau_m}\mathcal{P}_{\tau_{m-1}}\cdots\mathcal{P}_{\tau_1}$ we have $\mathcal{P}_{\tau_i}=\mathcal{T}$ for some $1\le i\le m-1$ then the sequence is not reduced.
\end{proposition}

\begin{proposition}
If a sequence $\mathcal{P}_{\tau_m}\mathcal{P}_{\tau_{m-1}}\cdots\mathcal{P}_{\tau_1}$ is reduced and then every $\mathcal{P}_{\tau_i}$ for $1\le i \le m-1$ is proper.
\end{proposition}

\begin{proof}
Suppose that there is some $\mathcal{P}_{\tau_i}$ for $1\le i \le m-1$ that is improper. Then this immediately contradicts Proposition~\ref{not reduced}. 
\end{proof}

We are now ready to discuss when sequences of partialisation functors result in totalisation.

\begin{proposition}
\label{proper partials not total}
If $\mathcal{P}_{\tau_m}\mathcal{P}_{\tau_{m-1}}\cdots\mathcal{P}_{\tau_1}$ is a sequence of proper partialisation functors then
\[
	\mathcal{P}_{\tau_m}\mathcal{P}_{\tau_{m-1}}\cdots\mathcal{P}_{\tau_1}\ne\mathcal{T}
\]
\end{proposition} 

\begin{proof}
For a proper $k$-partialisation functor we have $$\map{\mathcal{P}_{\tau}}{\pChC{k}{C}}{\pChC{k + 1 - \abs{\tau}}{C}}$$ and since $\abs{\tau} \le k-1$ this means that 
\[
	k + 1 - \abs{\tau} \ge 2.
\]
But this is true for any subsequent proper partialisation functor that we apply. Therefore the dimension of the codomain of  $\mathcal{P}_{\tau_m}\mathcal{P}_{\tau_{m-1}}\cdots\mathcal{P}_{\tau_1}$ is $\ge 2$ and so it can never be a totalisation functor.
\end{proof}

\begin{proposition}
\label{total seq cond}
Let $\mathcal{P}_{\tau_m}\mathcal{P}_{\tau_{m-1}}\cdots\mathcal{P}_{\tau_1}$ be a reduced sequence of partialisation functors such that $m\ge 2$, where $\mathcal{P}_{\tau_1}$ is a $k$-partialisation functor. Then the following statements are equivalent: 
\begin{enumerate}
\item[i)] $\mathcal{P}_{\tau_m}\mathcal{P}_{\tau_{m-1}}\cdots\mathcal{P}_{\tau_1} = \mathcal{T}_k$. 
\item[ii)] $k + m - \sum_{i=1}^m\abs{\tau_i} = 1$. 
\item[iii)] $\mathcal{P}_{\tau_m}$ is a totalisation functor.
\end{enumerate}
\end{proposition}

\begin{proof}
$\mbox{i)}\iff\mbox{iii)}$ First we note that since $\mathcal{P}_{\tau_m}\mathcal{P}_{\tau_{m-1}}\cdots\mathcal{P}_{\tau_1}$ is reduced that means that the only place for a totalisation functor to appear is at the end of the sequence, and in that case it would certainly be true that 
\[
	 \mathcal{P}_{\tau_m}\mathcal{P}_{\tau_{m-1}}\cdots\mathcal{P}_{\tau_1} = \mathcal{T}_k.
\]
Conversely, suppose that
\[
	 \mathcal{P}_{\tau_m}\mathcal{P}_{\tau_{m-1}}\cdots\mathcal{P}_{\tau_1} = \mathcal{T}_k
\]
and $\mathcal{P}_{\tau_m}\ne\mathcal{T}$. This immediately gives us a contradiction since the sequence is proper, but by Proposition~\ref{proper partials not total} it cannot be the totalisation functor. Therefore $\mathcal{P}_{\tau_m}=\mathcal{T}$. 

$\mbox{i)}\iff\mbox{ii)}$ The dimension counting follows from simply considering the codomain of the sequence. First observe that 
$$\map{\mathcal{P}_{\tau_2}\mathcal{P}_{\tau_1}}{\pChC{k}{C}}{\pChC{k + 2 - \abs{\tau_1} - \abs{\tau_2}}{C}}.$$ Following this line of argument, we see that the codomain of $$\mathcal{P}_{\tau_m}\mathcal{P}_{\tau_{m-1}}\cdots\mathcal{P}_{\tau_1}$$ is $\pChC{k + m - \sum_{i=1}^m\abs{\tau_i}}{C}$. Now $\mathcal{P}_{\tau_m}\mathcal{P}_{\tau_{m-1}}\cdots\mathcal{P}_{\tau_1} =  \mathcal{T}_k$ if and only if $$\pChC{k + m - \sum_{i=1}^m\abs{\tau_i}}{C} = \boldsymbol{Ch}(\mathscr{C}).$$ Or in other words $k + m - \sum_{i=1}^m\abs{\tau_i} = 1$. 
\end{proof}

\section{Spectral sequences of polycomplexes}
In this section we will restrict our focus to non-negatively graded polycomplexes. When considering a given bicomplex $C$, we easily obtain two filtrations on the total complex by restricting the size of each index, that is 
\[
	F_1^t\mathcal{T}(C)^n = \bigoplus_{\substack{x_1+x_2 = n,\\ x_1\ge t}} C^{(x_1, x_2)}
\]
and 
\[
	F_2^t\mathcal{T}(C)^n = \bigoplus_{\substack{x_1+x_2 = n,\\ x_2\ge t}} C^{(x_1, x_2)}.
\]
which we call the \emph{vertical} and \emph{horizontal} filtrations respectively of $C$. Then clearly we have
\[
	F_i^0\mathcal{T}(C)^n= \mathcal{T}(C)^n
\]
and when $t>n$, we have$F_i^t\mathcal{T}(C)^n =0$. Hence, these two filtrations are canonically bounded and give rise to bounded convergent spectral sequences of $\mathcal{T}(C)$ (compare \cite{GeMa, McC, Wei}). 

These filtrations can be easily generalised to an arbitrary $k$ dimensional polycomplex, one for each restriction of an appropriate combination of indices, such that each one is canonically bounded. For example, for a tricomplex $C$, indexed by $(x_1,x_2,x_3)$, there are six canonically bounded filtrations, associated with the following conditions:
\[
	x_1\ge s, \quad x_2\ge s, \quad x_3\ge s, \quad x_1+x_2\ge s, \quad x_1+x_3 \ge s, \quad x_2+x_3\ge s.
\]
This is equivalent to choosing one index out of three and two indices out of three, so in general there are
\[
	\sum_{i=1}^{k-1}\nCr{k}{i} =  \sum_{i=0}^k\nCr{k}{i} - \nCr{k}{0} - \nCr{k}{k} = 2^k - 2
\]
canonically bounded filtrations associated with a $k$-polycomplex $C$, thus we obtain the following result.

\begin{theorem}
\label{spec seqs of k comp}
For every non-negatively graded $k$-polycomplex $C$ there are (at least) $2^k - 2$ convergent spectral sequences calculating $H^*(\mathcal{T}(C))$. 
\end{theorem}

\begin{lemma}
\label{polycomp spec E1}
Let $C$ be a non-negatively graded $k$-polycomplex for $k\ge 2$, $F$ the filtration of $\mathcal{T}(C)$ given by
\[
	F^s\mathcal{T}(C)^n = \bigoplus_{\substack{\sum x_j = n,\\ \sum_{x_i\in A} x_i\ge s}}C^{(x_1, \dots, x_k)}
\]
such that $A\subset \{x_1,\dots, x_k\}$ is a proper nonempty subset, and $E$ the spectral sequence associated with $F$, then
\[
	{E^{p,q}_1} = H^q(\mathcal{T}(C[\textstyle \sum_{x_i\in A} x_i=p]))
\]
where $C[\sum_{x_i\in A} x_i=p]$ is the $(k-1)$-polycomplex obtained by fixing $\sum_{x_i\in A} x_i = p$ in $C$. 
\end{lemma}

\begin{proof}
Observe that
\[
	{E^{p, q}_0} = \frac{\displaystyle\bigoplus_{\substack{\sum x_j = p+q, \\\sum_{x_i\in A} x_i\ge p}} C^{(x_1,\dots, x_k)}}{\displaystyle\bigoplus_{\substack{\sum x_j = p+q,\\ \sum_{x_i\in A} x_i\ge p+1}} C^{(x_1,\dots, x_k)}} \simeq \bigoplus_{\substack{\sum_{j\notin A}x_j = q,\\ \sum_{x_i\in A} x_i=p}}C^{(x_1,\dots, x_k)}.
\]
Then the vertical differential $\map{d_0}{{E^{p, q}_0}}{{E^{p, q+1}_0}}$ is simply $\sum_{j\notin A}\partial_j$, which is the differential of $\mathcal{T}(C[\sum_{x_i\in A} x_i=p])$. Therefore each column ${E^{p,*}_0}$ of the ${E_0}$-page of the spectral sequence $E$ is $\mathcal{T}(C[\sum_{x_i\in A} x_i=p])$. So we obtain our result by taking cohomology.
\end{proof}

\begin{example}
It will be beneficial to clarify the lemma above by considering the example of a tricomplex. So let $C$ be a tricomplex indexed by $C^{(x_1,x_2,x_3)}$ and consider the filtration $F$ given by 
\[
	F^s\mathcal{T}(C)^n = \bigoplus_{\substack{x_1+x_2+x_3 = n,\\ x_1\ge s}}C^{(x_1,x_2,x_3)}
\]
Then the column $E^{0,\ast}_0$ for example is the total complex of $C[ x_1=0]$, which in this case is the bicomplex 
\[
\begin{tikzcd}
\tvdots                                                                                        & \tvdots                                                                     & \tvdots                                                           & \\   
\arrow{r} C^{(0,0, 2)} \arrow{u}                                         & \arrow{r} C^{(0,1, 2)} \arrow{u}       & \arrow{r} C^{(0,2, 2)}  \arrow{u}           &  \cdots \\
 \arrow{r} C^{(0,0, 1)} \arrow{u}     &\arrow{r} C^{(0,1, 1)} \arrow{u}   &  \arrow{r} C^{(0,2, 1)} \arrow{u}       & \cdots  \\
 \arrow{r}[swap]{\partial_2} C^{(0, 0,0)}\arrow{u}{\partial_3}            & \arrow{r} C^{(0,1, 0)} \arrow{u}          &\arrow{r} C^{(0,2, 0)} \arrow{u}     & \cdots
\end{tikzcd}
\]
or in other words it is the total complex of the bicomplex sitting at the $x_1=0$ position of $C$. Similarly $E^{1,\ast}_0$ is the total complex of the bicomplex sitting at the $x_1=1$ position of $C$ and so on. 

Note that the $\partial_1$ differential doesn't appear in $C[x_1=0]$. This is true for all $C[x_1=p]$, and therefore the spectral sequence $E$ arising from $F$ is the spectral sequence that ``forgets'' the $\partial_1$ differential. 

Now consider the filtration $F$ given by
\[
	F^s\mathcal{T}(C)^n =  \bigoplus_{\substack{x_1+x_2+x_3 = n,\\ x_1+x_2\ge s}}C^{(x_1,x_2,x_3)}
\]
Then $C[x_1+x_2=1]$ for example is the bicomplex  
\[
\begin{tikzcd}
\tvdots                                                          & \tvdots                          \\   
 C^{(0,1, 2)} \arrow{u}                                & C^{(1,0, 2)} \arrow{u}        \\
 C^{(0,1, 1)} \arrow{u}                               &C^{(1,0, 1)} \arrow{u}    \\
  C^{(0, 1,0)}\arrow{u}{\partial_3}            &C^{(1,0, 0)} \arrow{u}{\partial_3}          
\end{tikzcd}
\]
which is the bicomplex in $C$ that intersects with the $x_1+x_2=1$ plane, and we see that the differentials $\partial_1$ and $\partial_2$ have been forgotten. And so for this filtration $E^{p,q}_0$ is $\mathcal{T}(C[x_1+x_2=p])^q$ and is given by
\[
	\mathcal{T}(C[x_1+x_2=p])^q = \bigoplus_{\substack{x_3 = q,\\ x_1+x_2= p}}C^{(x_1,x_2,x_3)}
\]
\end{example}

In the more general setting of a $k$-polycomplex, we can say that when applying the filtration $F$ coming from the condition 
\[
	\sum x_i \ge s
\]
for some subset of the indices $\{x_1,\dots, x_k\}$, that for any $k$-polycomplex $C$ the column $E_0^{p,\ast}$ is the total complex of a $(k-1)$-polycomplex that intersects with the plane $\sum x_i = p$. We also observe that the differentials $\partial_i$ are all forgotten, and therefore each of the $2^k-2$ spectral sequences of $C$ are the spectral sequences that arise from all the different possible combinations of forgetting the differentials and their respective $(k-1)$-polycomplexes. We have the following general situation

\begin{theorem}
Let $C$ be a non-negatively graded $k$-polycomplex for $k \ge 3$ indexed by $(y_1, y_2, \dots, y_k)$, then for each $i \in [k]$ there are two spectral sequences $\prescript{}{1}{E}$ and $\prescript{}{2}{E}$ with
\begin{align*}
	& \prescript{}{1}{E_2^{p, q}} \simeq H^p_{\tau\varepsilon}H_i^q(\mathcal{T}(\mathcal{E}^*_i(C))^p), \\
	& \prescript{}{2}{E_2^{p, q}} \simeq H_i^pH^q_{\tau\varepsilon}(\mathcal{T}(\mathcal{E}^p_i(C))^*)
\end{align*}
where $H_i$ is the $i$-th cohomology of $C$ and $H_{\tau\varepsilon}$ is the cohomology of $\mathcal{T}(\mathcal{E}^p_i(C))$ for each $p$, such that each spectral sequence converges to $H^*(\mathcal{T}(C))$. Furthermore $\prescript{}{1}{E}$ and $\prescript{}{2}{E}$ arise from the filtrations on $\mathcal{T}(C)$ associated with the conditions $\sum_{j\ne i}y_j \ge t$ and $y_i \ge t$ respectively.
\end{theorem} 

\begin{proof}
Recall Proposition~\ref{part pres tot} which tells us that the partialisation functors preserve the total complex. Then for a given polycomplex we can partialise to a bicomplex and then apply the well known methods for constructing spectral sequences for bicomplexes. These spectral sequences will then converge to the cohomology of the total complex of $C$ (compare \cite{GeMa, McC, Wei}).

For each $i$ let $\tau_i = [k]\setminus\{i\}$, then $\mathcal{P}_{\tau_i}(C)$ is a bicomplex where each of the horizontal cochain complexes is the total complex of the extracted $(k-1)$-polycomplex for each non-negative value of $y_i$, and the vertical differential is $\partial_i$. That is, we have the bicomplex
\[
\begin{tikzcd}
\tvdots                                                                                        & \tvdots                                                                     & \tvdots                                                           & \\   
\arrow{r}  \mathcal{T}(\mathcal{E}_i^2(C))^0\arrow{u}                                         & \arrow{r}  \mathcal{T}(\mathcal{E}_i^2(C))^1 \arrow{u}       & \arrow{r}  \mathcal{T}(\mathcal{E}_i^2(C))^2 \arrow{u}           &  \cdots \\
 \arrow{r}  \mathcal{T}(\mathcal{E}_i^1(C))^0\arrow{u}     &\arrow{r}  \mathcal{T}(\mathcal{E}_i^1(C))^1 \arrow{u}   &  \arrow{r}  \mathcal{T}(\mathcal{E}_i^1(C))^2 \arrow{u}       & \cdots  \\
 \arrow{r}[swap]{\sum_{j\ne i}\partial_j} \mathcal{T}(\mathcal{E}_i^0(C))^0\arrow{u}{\partial_i}            & \arrow{r}  \mathcal{T}(\mathcal{E}_i^0(C))^1 \arrow{u}          &\arrow{r} \mathcal{T}(\mathcal{E}_i^0(C))^2 \arrow{u}     & \cdots
\end{tikzcd}
\]
which we will denote as $\mathcal{T}\mathcal{E}_i(C)$. Then we simply apply the vertical and horizontal filtrations on the total complex of this bicomplex and the theorem describing the $E_2$ pages of the resulting spectral sequences (cf.~\cite[Theorem 2.15]{McC}) and we obtain our result. Specifically, the vertical filtration is 
\[
	F_1^t\mathcal{T}(\mathcal{T}\mathcal{E}_i(C))^n = \bigoplus_{\substack{x_1+x_2 = n,\\ x_1\ge t}} \mathcal{T}(\mathcal{E}_i^{x_2}(C))^{x_1}.
\]
However, recall that 
\[
	\mathcal{T}(\mathcal{E}_i^{x_2}(C))^{x_1} = \mathcal{P}_{\tau_i}(C)^{(x_1, x_2)} = \bigoplus_{\substack{ y_i = x_2\\ \sum_{j\ne i}y_j = x_1}}C^{\boldsymbol{y}}
\]
so the vertical filtration corresponds to the condition $\sum_{j\ne i}y_j \ge t$, and the second page of the vertical filtration spectral sequence $\prescript{}{1}{E}$ is found by taking first the vertical cohomology $H_i$ and then the induced horizontal cohomology $H_{\tau\varepsilon}$, that is
\[
	\prescript{}{1}{E_2^{p, q}} \simeq H^p_{\tau\varepsilon}H_i^q(\mathcal{T}(\mathcal{E}^*_i(C))^p).
\]
Similarly, by inspection we see that the horizontal filtration 
\[
	F_2^t\mathcal{T}(\mathcal{T}\mathcal{E}_i(C))^n = \bigoplus_{\substack{x_1+x_2 = n,\\ x_2\ge t}} \mathcal{T}(\mathcal{E}_i^{x_2}(C))^{x_1}
\]
corresponds to $y_i\ge t$, and furthermore the second page of $\prescript{}{2}{E}$ is
\[
	\prescript{}{2}{E_2^{p, q}} \simeq H_i^pH^q_{\tau\varepsilon}(\mathcal{T}(\mathcal{E}^p_i(C))^*).
\]
And so we are done.
\end{proof}

When $k = 3$, the spectral sequences described by the above theorem cover all the $2^k - 2$ spectral sequences referred to in Theorem~\ref{spec seqs of k comp}. However this stops being true for all $k >3$. We have the following general situation

\begin{proposition}
\label{spec seq morphs prop}
Let $C$ be a non-negatively graded $k$-polycomplex where $k\ge 3$ and consider the filtration $F$ on $C$ coming from the condition
\[
	\sum_{r=1}^m x_{i_r}\ge t
\]
and the filtration $F^\prime$ coming from the condition
\[
	\sum_{r=1}^n x_{j_r}\ge t
\]
such that $n>m$ and $\{x_{i_1},\dots, x_{i_m}\}\subset\{x_{j_1},\dots,x_{j_n}\}$, then there is a morphism of spectral sequences $\map{f}{E}{E^\prime}$ where $E$ and $E^\prime$ are the spectral sequences arising from $F$ and $F^\prime$ respectively.
\end{proposition}

\begin{proof}
Since $\{x_{i_1},\dots, x_{i_m}\}\subset\{x_{j_1},\dots,x_{j_n}\}$ then
\[
	\sum_{r=1}^n x_{j_r} = \sum_{r=1}^m x_{i_r} + \sum_{x_{j_r}\in S} x_{j_r}
\]
where $S =  \{x_{j_1},\dots,x_{j_n}\}\setminus\{x_{i_1},\dots, x_{i_m}\}$ and therefore 
\[
	\sum_{r=1}^m x_{i_r}\ge t \ge t - \sum_{x_{j_r}\in S} x_{j_r}.
\]
So if indices $(x_1,\dots, x_k)$ satisfy $\sum_{r=1}^m x_{i_r}\ge t$ then they also satisfy $$\sum_{r=1}^n x_{j_r}\ge t$$ And therefore $F^t\mathcal{T}(C)^n\subset {F^\prime}^t\mathcal{T}(C)^n$.

Now, consider the inclusion $\map{i}{(\mathcal{T}(C), F)}{(\mathcal{T}(C), F^\prime)}$ as a morphism of filtered cochain complexes, then by~\cite[Theorem 3.5]{McC} this induces a morphism of spectral sequences $\map{f}{E}{E^\prime}$.
\end{proof}

\section*{Acknowledgements}
\noindent The second author was supported by a UKRI/EPSRC PhD Fellowship Grant and the University of Leicester. The first author is a member of GNSAGA (INdAM) and is partially supported by PRIN project Moduli spaces and special varieties (2022) and the University of Pavia.

\end{document}